\documentclass[11pt,reqno,a4paper]{amsart}
\usepackage[T1]{fontenc}
\usepackage{lmodern,mathtools,amssymb,amsthm}
\usepackage[a4paper,left=26mm,right=26mm,top=26mm,bottom=28mm,headheight=12pt]{geometry}
\usepackage{booktabs,tabularx,microtype}
\usepackage[hidelinks]{hyperref}
\usepackage{textcase}
\hypersetup{pdftitle={Rainbow path-length spectra under a local Ore condition},pdfauthor={Ailian Chen, Nayi Jin, Jiahuang Lin},pdfsubject={Rainbow path-length spectra under a local Ore condition},pdfkeywords={Graph system, rainbow path, path-length spectrum, local Ore condition, Hamilton path},pdfdisplaydoctitle=true}
\newtheorem{theorem}{Theorem}[section]
\newtheorem{lemma}[theorem]{Lemma}
\theoremstyle{definition}
\newtheorem{definition}[theorem]{Definition}
\allowdisplaybreaks[1]
\newcommand{\cG}{\mathcal G}
\newcommand{\dG}{d_{\mathcal G}}
\newcommand{\dg}{\delta_{\mathcal G}}
\newcommand{\Ecap}{E_{\cap}}
\newcommand{\col}{\operatorname{col}}
\newcommand{\dcup}{\mathbin{\dot\cup}}
\title[Rainbow path-length spectra]{Rainbow path-length spectra under a local Ore condition}
\author[A. Chen, N. Jin, J. Lin]{%
\NoCaseChange{Ailian Chen}\textsuperscript{$a,*$}\qquad
\NoCaseChange{Nayi Jin}\textsuperscript{$a$}\qquad
\NoCaseChange{Jiahuang Lin}\textsuperscript{$a$}}
\thanks{\textsuperscript{$a$} Department of Mathematics and Statistics, Fuzhou University, Fuzhou 350108, Fujian, China.}
\thanks{\textsuperscript{$*$} Corresponding author: Ailian Chen. E-mail: \texttt{elian1425@fzu.edu.cn}.}
\thanks{E-mails: \texttt{1262698242@qq.com} (Nayi Jin), \texttt{2182889071@qq.com} (Jiahuang Lin).}
\date{}
\begin{document}
\maketitle

{\centering\bfseries Abstract\par}
\smallskip
Let $\cG=(G_1,\ldots,G_n)$ be a graph system on a common $n$-vertex set. Write $\dg(x)=\min_i d_{G_i}(x)$ and $\Ecap=\bigcap_i E(G_i)$, and let $\dG(x,y)$ be the length of a shortest rainbow $x$--$y$ path. Suppose that every layer is $2$-connected and that
\[
\dG(x,y)\le2,\quad xy\notin\Ecap\qquad\Longrightarrow\qquad \dg(x)+\dg(y)\ge n.
\]
We prove that whenever $d=\dG(u,v)\ge3$, there is a rainbow $u$--$v$ path of every length from $d$ to $n-1$. The distance restriction cannot be dropped, even when all layers are the same nonbipartite graph. The proof extends paths while reserving a chord in an unused colour that supplies each intermediate length; separate degree counts handle the final two omitted vertices.
\par

\section{Introduction}
Dirac's and Ore's theorems \cite{Dirac,Ore} give degree conditions for Hamiltonicity; Williamson \cite{Williamson} obtained a sharp condition for panconnectivity. Local Ore conditions were developed in \cite{ABHV}. Asratian and Sarkisian \cite{AS} proved a long-distance path-spectrum theorem, and \cite{AHS} characterized panconnectivity under a stronger local condition. We study prescribed-endpoint path-length spectra in graph systems.

Let $[n]=\{1,\ldots,n\}$ and let $\cG=(G_1,\ldots,G_n)$ be an indexed family of finite simple graphs on a common vertex set $V$, where $|V|=n$. We refer to each $G_i$ as a layer of $\cG$ and call $\cG$ diagonal if $G_1=\cdots=G_n$. A graph $H$ on a subset of $V$ is rainbow if there is an injection $\phi:E(H)\to[n]$ such that $e\in E(G_{\phi(e)})$ for every $e\in E(H)$. For each rainbow graph $H$, fix such an assignment and call $\phi(e)$ the assigned colour of $e$. Membership of $e$ in $E(G_i)$ need not imply $\phi(e)=i$. Path length means number of edges. The rainbow $u$--$v$ path-length spectrum is the set of lengths of all rainbow $u$--$v$ paths. The rainbow distance $\dG(x,y)$ is the minimum length of a rainbow $x$--$y$ path, or $\infty$ if none exists. Let $N_i(x)$ and $d_i(x)$ be the neighbourhood and degree in $G_i$. Put
\[
\dg(x)=\min_{i\in[n]}d_{G_i}(x),\qquad
\Ecap=\bigcap_{i\in[n]} E(G_i).
\]
We call $\dg(x)$ the system degree of $x$ and the members of $\Ecap$ common edges.
Our local Ore condition is
\begin{equation*}\tag{LO}\label{eq:LO}
\dG(x,y)\le2,\quad xy\notin\Ecap\qquad\Longrightarrow\qquad
\dg(x)+\dg(y)\ge n
\end{equation*}
for all distinct $x,y\in V$.

\begin{theorem}\label{thm:main}
Let $\cG=(G_1,\ldots,G_n)$ be a graph system on a common $n$-vertex set. Suppose that every $G_i$ is $2$-connected and that (LO) holds. If $d=\dG(u,v)\ge3$, then there is a rainbow $u$--$v$ path of every integer length $\ell$ with $d\le\ell\le n-1$.
\end{theorem}

Connectedness of the layers already makes every rainbow distance finite: a rainbow tree on fewer than $n$ vertices extends by a crossing edge in an unused connected layer, yielding a rainbow spanning tree.

For $G_1=\cdots=G_n=G$, condition (LO) implies $d_G(x)+d_G(y)\ge |N_G(x)\cup N_G(y)\cup N_G(w)|$ for every path $xwy$ with $xy\notin E(G)$. As $d_{\mathcal G}(u,v)\ge3$ excludes a complete bipartite graph in the diagonal case, Asratian--Sarkisian's theorem \cite{AS} gives the diagonal conclusion. Their use of paths containing two consecutive edges of a triangle motivates our use of chords in unused colours, with the chord colour kept unused during exchanges.

Joos and Kim \cite{JK} proved the transversal Dirac theorem; related path and cycle results appear in \cite{CSWW,CWZ,LLLP}. Rainbow panconnectivity was studied for $n$ layers in \cite{LLL} and $n-1$ layers in \cite{SWW}; the odd-order restriction in \cite{SWW} was removed in \cite{MYZ}. See also \cite{survey}. Under Ore hypotheses, \cite{LWY} gives cycle spectra from cross-layer degree sums, while \cite{LL} gives a Hamiltonicity--Hamiltonian-connectedness alternative from layerwise degree sums. Under (LO), \cite{CC} proves rainbow Hamiltonicity and \cite{CL} establishes rainbow cycle spectra for lengths $4,\ldots,n$ through each vertex, except for diagonal balanced complete bipartite systems. Our theorem specifies both endpoints and every length from their rainbow distance to $n-1$.

The diagonal example in \cite{CC} separates the local and global Ore conditions. A non-diagonal variation is as follows. Let $n=2t+2$, $t\ge3$, and $V=\{u,v\}\dcup A\dcup B$, where $|A|=|B|=t$. In every layer, let $u$ have neighbourhood $A$ and $v$ neighbourhood $B$, and let the subgraph on $A\cup B$ be $K_{2t}$ minus a matching $M_i$. Choose one $M_i$ empty and another nonempty. Each layer is $2$-connected, $\dg(u)=\dg(v)=t$, and every vertex in $A\cup B$ has system degree at least $2t-1$. Thus every pair $xy\ne uv$ with $xy\notin\Ecap$ has system degree sum at least $n$. Also $\dG(u,v)=3$, whereas $d_i(u)+d_j(v)=n-2$ for all $i,j$. These non-diagonal examples lie outside the global Ore setting. Under minimum degree $n/2$ in every layer, however, if $xy\notin E(G_i)$ for every $i\in[n]$, then the neighbourhoods $N_a(x)$ and $N_b(y)$ for distinct $a,b\in[n]$ intersect: their sizes sum to at least $n$, and both are contained in $V\setminus\{x,y\}$. Thus every rainbow distance is at most two.

The conclusion can fail at distance two, even for a nonbipartite diagonal system. For $n=2t\ge8$, take $G=K_{t,t}+y_1y_2$, with parts $X,Y$ and $y_1,y_2\in Y$, and set every layer equal to $G$. The hypotheses hold. Distinct $y_0,y_3\in Y\setminus\{y_1,y_2\}$ have distance two, but a three-edge path between them would have to use $y_1y_2$ as its first or last edge, which is impossible.

We first construct a path with a chord in an unused colour joining vertices at distance two along the path, then extend it by one or two edges using Theorem~\ref{thm:extension}. Replacing the corresponding two-edge subpath by the chord supplies intermediate lengths; the terminal results complete the spectrum. Distances three and four require separate initial constructions.

For a rainbow path $P$, write $\col(P)$ for its set of assigned colours and $F(P)=[n]\setminus\col(P)$ for its set of unused colours. Put $N_i(x,U)=N_i(x)\cap U$ and $d_i(x,U)=|N_i(x,U)|$. We orient paths as $P=x_0\cdots x_m$; $x_iPx_j$ denotes a forward subpath and $x_i\overleftarrow P x_j$ a reverse subpath. Superscripts $+$ and $-$ denote successors and predecessors, also for sets on which these maps are defined. Reversing and reindexing $P$ swaps these maps but leaves assigned colours unchanged.

\section{Path switches and degree counts}
Throughout the proof, $\cG$ satisfies the hypotheses of Theorem~\ref{thm:main}. Lemmas~\ref{lem:insertion} and \ref{lem:switch} use only their stated path and colour assumptions.

\begin{lemma}[Unused-colour chords]\label{lem:chords}
Let $P=x_0\cdots x_d$ be a shortest rainbow $x_0$--$x_d$ path. If $c\in F(P)$ and $|i-j|\ge2$, then $x_ix_j\notin E(G_c)$.
\end{lemma}
\begin{proof}
Such an edge, assigned colour $c$, would replace $x_iPx_j$ (for $i<j$) and give a shorter rainbow path.
\end{proof}

\begin{lemma}[Cross-colour inequality]\label{lem:cross}
If $xwy$ is a rainbow two-edge path and $xy\notin\Ecap$, then for any colours $\alpha,\beta,\gamma$,
\[
|N_\alpha(x)\cap N_\beta(y)|\ge
|N_\gamma(w)\setminus(N_\alpha(x)\cup N_\beta(y))|.
\]
\end{lemma}
\begin{proof}
Put $A=N_\alpha(x)$, $B=N_\beta(y)$ and $C=N_\gamma(w)\setminus(A\cup B)$. By (LO), $|A|+|B|\ge n$, while $|A\cup B|\le n-|C|$. Thus $|A\cap B|\ge n-|A\cup B|\ge |C|$.
\end{proof}

We use the injectivity of the successor map: if $(W\setminus E)^+\subseteq X\setminus Y$, then
\begin{equation}\label{eq:inject}
|X\setminus Y|\ge |W|-|W\cap E|.
\end{equation}
The analogous statement holds for predecessors.

\begin{definition}
Let $P=x_0\cdots x_m$ be rainbow. A pair $(x_j,\rho)$ is a deletion certificate if $1\le j\le m-1$, $\rho\in F(P)$ and $x_{j-1}x_{j+1}\in E(G_\rho)$. We call $P$ $\rho$-certified, or simply certified; the certificate is interior if $2\le j\le m-2$, in which case we call $P$ interior $\rho$-certified, or simply interior-certified. A path edge is internal if neither of its endpoints is an endpoint of the path. Relative to a fixed certificate, a path edge is safe if it is not incident with $x_j$.
\end{definition}
Deleting $x_j$ and assigning colour $\rho$ to the chord $x_{j-1}x_{j+1}$ gives a rainbow path of length $m-1$ with the same endpoints.

\begin{lemma}[Insertion]\label{lem:insertion}
Let $P$ be a rainbow path. Suppose that $xy$ is a path edge of colour $\kappa$, $z\notin V(P)$, and $xz\in E(G_a)$, $zy\in E(G_b)$ for distinct $a,b\in F(P)$. Replacing $xy$ by $xzy$ gives a rainbow path one edge longer, with deletion certificate $(z,\kappa)$.
\end{lemma}
\begin{proof}
Use colours $a,b$ on the new edges. The colour $\kappa$ of $xy$ becomes unused and is available on the chord $xy$.
\end{proof}

\begin{lemma}[Certificate-preserving switches]\label{lem:switch}
Let $P=x_0\cdots x_m$ have an interior certificate $(x_r,\rho)$.
\begin{enumerate}
\item[(i)] If $x_ix_{i+1}$ is safe and $z,p\notin V(P)$ are distinct, with the edges $x_iz,zp,px_{i+1}$ belonging to three distinct colours of $F(P)\setminus\{\rho\}$, replacing $x_ix_{i+1}$ by $x_izpx_{i+1}$ gives an interior $\rho$-certified path of length $m+2$.
\item[(ii)] Suppose $0\le i<j\le m-1$, both $x_ix_{i+1}$ and $x_jx_{j+1}$ are safe, and $z\notin V(P)$. If
\[
x_iz\in E(G_a),\qquad zx_j\in E(G_b),\qquad x_{i+1}x_{j+1}\in E(G_c)
\]
for distinct $a,b,c\in F(P)\setminus\{\rho\}$, then
\begin{equation}\label{eq:certswitch}
x_0Px_i-z-x_j\overleftarrow P x_{i+1}-x_{j+1}Px_m
\end{equation}
is an interior $\rho$-certified path of length $m+1$.
\end{enumerate}
\end{lemma}
\begin{proof}
In each case the displayed order uses every vertex of $P$ once, together with the new vertices. Retained path edges keep their colours, including under reversal, and the joining edges receive the stated unused colours. In (ii), the colour assignments of the two removed edges are discarded. When $j=i+1$, the second removed edge reappears as a joining edge of colour $c$; its original colour remains unused. Neither edge at $x_r$ is removed or recoloured, so its two neighbours remain adjacent to it, possibly in reverse order. Those neighbours are internal vertices and $\rho$ remains unused. Thus the interior certificate is preserved.
\end{proof}

\begin{lemma}[Insertion in a four-vertex subpath]\label{lem:four}
Let $P=x_0\cdots x_d$ be a shortest rainbow $u$--$v$ path, where $3\le d\le n-2$. For distinct $a,b\in F(P)$, put $O=V\setminus V(P)$. For each $0\le i\le d-3$, at least one of
\[
N_a(x_i,O)\cap N_b(x_{i+1},O),\qquad
N_b(x_{i+2},O)\cap N_a(x_{i+3},O)
\]
is nonempty.
\end{lemma}
\begin{proof}
Lemma~\ref{lem:chords} excludes all unused-colour chords. Applying (LO) to the two consecutive two-edge subpaths gives
\[
\begin{aligned}
d_a(x_i,O)+d_b(x_{i+2},O)&\ge n-4+\mathbf 1_{\{i=0\}},\\
d_b(x_{i+1},O)+d_a(x_{i+3},O)&\ge n-4+\mathbf 1_{\{i=d-3\}}.
\end{aligned}
\]
Here an internal path vertex has at most two neighbours on $P$ in an unused colour, and an endpoint at most one. If both stated intersections were empty, their degree sums would each be at most $|O|$. Hence
\[
2n-8+\mathbf 1_{\{i=0\}}+\mathbf 1_{\{i=d-3\}}\le2|O|=2(n-d-1),
\]
If $d\ge4$, the right-hand side is at most $2n-10$, whereas the left-hand side is at least $2n-8$. If $d=3$, then $i=0=d-3$, and the inequality gives $2n-6\le2n-8$. Both cases yield a contradiction.
\end{proof}
Taking $i=0$ gives a certified path of length $d+1$. For $d\ge5$, taking $i=1$ inserts into an internal edge and gives an interior certificate.

For $P=x_0\cdots x_m$ and $S\subseteq[n]$, define
\[
C_S(z,x_i)=\{s\in S:zx_i\in E(G_s)\},\qquad
A_S(z)=\{x_i\in V(P): C_S(z,x_i)\ne\varnothing\}.
\]
The members of $A_S(z)$ are the $S$-neighbours of $z$ on $P$. An $S$-incidence is a pair $(zx_i,s)$ with $z\notin V(P)$, $x_i\in V(P)$, $s\in S$ and $zx_i\in E(G_s)$.

\begin{lemma}[Forced ear]\label{lem:ear}
Let $P=x_0\cdots x_m$ be a rainbow $u$--$v$ path, where $\dG(u,v)\ge3$ and $m\le n-3$. Suppose that no rainbow $u$--$v$ path has length $m+1$. Let $S\subseteq F(P)$ with $|S|\ge3$. Choose an $S$-incidence $(zx_i,a)$ minimizing $\min\{i,m-i\}$, and orient $P$ so that $i\le m-i$. Put $x=x_i$, $y=x_{i+1}$. For every distinct $b,c\in S\setminus\{a\}$, there is $q\notin V(P)\cup\{z\}$ with $zq\in E(G_b)$ and $qy\in E(G_c)$.
\end{lemma}
\begin{proof}
An $S$-incidence exists by connectedness of the layers. An insertion would give the excluded length, so $zy\notin E(G_b)\cup E(G_c)$. The rainbow two-edge path $zxy$ and (LO) yield
\begin{equation}\label{eq:ear-degree}
d_b(z)+d_c(y)\ge n.
\end{equation}
Moreover, $zx_m\notin E(G_b)$: if $i>0$, such an incidence contradicts minimality; if $i=0$, colours $a,b$ give the rainbow two-edge path $uzv$.

Define
\[
I_b=\{j\in\{0,\ldots,m-1\}:zx_j\in E(G_b)\},\qquad
I_c=\{j\in\{0,\ldots,m-1\}:yx_{j+1}\in E(G_c)\}.
\]
We claim that
\begin{equation}\label{eq:indexdisjoint}
I_b\cap I_c=\varnothing.
\end{equation}
Otherwise, take $j\in I_b\cap I_c$ and put $w=x_j$, $w^+=x_{j+1}$. The case $j=i$ is impossible by simplicity, and $j=i+1$ is excluded by $zy\notin E(G_b)$. In the remaining cases the paths
\begin{equation}\label{eq:earswitch}
\begin{cases}
x_0Pw-z-x\overleftarrow P w^+-yPx_m,&j<i,\\
x_0Px-z-w\overleftarrow P y-w^+Px_m,&j>i+1
\end{cases}
\end{equation}
give length $m+1$, using colours $b,a,c$ or $a,b,c$, respectively, on the three joining edges. All retained edges keep their colours. If $j=i-1$, the old edge $xy=w^+y$ is recoloured with $c$ and its old colour is discarded. This contradicts the absence of the required length.

By \eqref{eq:indexdisjoint}, $|I_b|+|I_c|\le m$. Since $zx_m\notin E(G_b)$, we have $d_b(z,V(P))=|I_b|$, and $d_c(y,V(P))\le |I_c|+1$. Consequently
\[
d_b(z,V(P))+d_c(y,V(P))\le m+1.
\]
Putting $O=V\setminus V(P)$, equation \eqref{eq:ear-degree} gives
\[
d_b(z,O)+d_c(y,O)\ge n-m-1.
\]
Both outside neighbourhoods lie in $O\setminus\{z\}$, which has size $n-m-2$. They therefore intersect, giving the required vertex $q$.
\end{proof}
Under the same hypotheses on $P$ and $S$, for fixed distinct colours $a,b,c\in S$, the counting argument also applies to any $S$-incidence $(zx_i,a)$ with $0\le i<m$, provided that $zx_m\notin E(G_b)$.

\begin{lemma}[Endpoint separation]\label{lem:endpoint}
Suppose that $\dG(u,v)\ge3$, and let $w\in V\setminus\{u,v\}$. If both sets $\{s\in[n]:uw\in E(G_s)\}$ and $\{s\in[n]:wv\in E(G_s)\}$ are nonempty, then they are the same singleton.
\end{lemma}
\begin{proof}
Distinct colours, one from each set, would give a rainbow $u$--$v$ path of length two.
\end{proof}

\section{Extension of certified paths}
\begin{theorem}[Certified path extension]\label{thm:extension}
Let $P$ be an interior-certified rainbow $u$--$v$ path of length $m\le n-4$, where $\dG(u,v)\ge3$. Then there is an interior-certified rainbow $u$--$v$ path of length $m+1$ or $m+2$.
\end{theorem}

Fix such a path $P=x_0\cdots x_m$, with $x_0=u$, $x_m=v$, and an interior certificate $(x_r,\rho)$. Put $L=x_{r-1}$, $C=x_r$ and $R=x_{r+1}$.

Throughout this section, suppose for a contradiction that neither length is attained by an interior-certified path. Fix a three-element set $S\subseteq F(P)\setminus\{\rho\}$. An insertion using two distinct colours of $S$ always gives an interior-certified path. Indeed, insertion into a safe edge preserves the old certificate; insertion into either remaining edge gives a new interior certificate by Lemma~\ref{lem:insertion}. We call $S$ endpoint-free if no vertex outside $P$ is joined to $x_0$ or $x_m$ in a colour of $S$.

\subsection{Neighbourhood structure}
\begin{lemma}\label{lem:two}
Some $z\notin V(P)$ has at least two $S$-neighbours on $P$.
\end{lemma}
\begin{proof}
Suppose every outside vertex has at most one. If $A_S(z)=\{w\}$ with $w\ne x_r$, choose a safe edge $wq$ incident with $w$ (such an edge exists because the certificate is interior), and choose $a\in S$ with $zw\in E(G_a)$. Write $S\setminus\{a\}=\{b,c\}$. Since $zq$ belongs to neither $G_b$ nor $G_c$, the rainbow two-edge path $zwq$ and the local Ore condition give $d_b(z)+d_c(q)\ge n$. Both neighbourhoods lie in $V\setminus\{z,q\}$, so $|N_b(z)\cap N_c(q)|\ge2$. At most one vertex of this intersection lies on $P$. Hence there is $p\notin V(P)\cup\{z\}$ with $zp\in E(G_b)$ and $pq\in E(G_c)$. Replacing $wq$ by $wzpq$ gives the excluded interior-certified extension by Lemma~\ref{lem:switch}. Thus every edge in a colour of $S$ between $V(P)$ and its complement meets $x_r$. Deleting $x_r$ disconnects each such layer, contrary to $2$-connectivity.
\end{proof}

\begin{lemma}\label{lem:adj}
Let $z\notin V(P)$. If $C_S(z,x_i)$ and $C_S(z,x_{i+1})$ are nonempty, then both are the same singleton.
\end{lemma}
\begin{proof}
Otherwise two distinct colours insert $z$ into $x_ix_{i+1}$.
\end{proof}

\begin{lemma}\label{lem:saturation}
Let $z\notin V(P)$. Suppose that $zx_i\in E(G_a)$ for some $a\in S$, the edge $x_ix_{i+1}$ is safe, and either $i=0$ or $C_S(z,x_m)=\varnothing$. Put $x=x_i$ and $y=x_{i+1}$. Then $C_S(z,x)=S$, and one of $C_S(z,L)$, $C_S(z,C)$ is $S$ while the other is empty.
\end{lemma}
\begin{proof}
Write $S\setminus\{a\}=\{b,c\}$. The absence of an insertion implies $zy\notin E(G_b)\cup E(G_c)$, and Lemma~\ref{lem:switch}(i) excludes any $p\notin V(P)\cup\{z\}$ with $zp\in E(G_b)$ and $py\in E(G_c)$. Replacing $xy$ by $xzpy$ would give the excluded interior-certified path of length $m+2$. Set
\[
W=N_b(z)\cap V(P),\qquad Y=N_c(y)\cap V(P),\qquad X=V(P)\setminus\{y\}.
\]
Since $N_b(z,O)$ and $N_c(y,O)$ are disjoint subsets of $O\setminus\{z\}$, where $O=V\setminus V(P)$, the local Ore condition applied to the rainbow two-edge path $zxy$ gives $|W|+|Y|\ge m+2$. As $|X|=m$ and $Y\subseteq X$, we obtain
\begin{equation}\label{eq:count}
|X\setminus Y|\le |W|-2.
\end{equation}
Recall that $zy\notin E(G_b)$, so $y\notin W$. If $w\in W\setminus\{x,x_m\}$ and $w^+\in Y$, the path-switch construction \eqref{eq:earswitch} used in the proof of Lemma~\ref{lem:ear} gives a rainbow $u$--$v$ path of length $m+1$. When $ww^+$ is safe, both edges to be removed are safe and Lemma~\ref{lem:switch} preserves the certificate. This also applies when $w=x_{i-1}$: the joining edge $xy$ is recoloured, so its original colour becomes unused. Thus, if $w\in W\setminus\{x,x_m\}$ and $w^+\in Y$, then $w\in\{L,C\}$. Moreover $x_m\notin W$: if $i=0$, such an edge gives a rainbow $u$--$v$ path in colours $a,b$; otherwise this follows from $C_S(z,x_m)=\varnothing$. Every member of $W\setminus\{x,L,C\}$ therefore has a successor distinct from $y$. Consequently, by \eqref{eq:inject} and \eqref{eq:count},
\[
(W\setminus\{x,L,C\})^+\subseteq X\setminus Y,\qquad
|W\cap\{x,L,C\}|\ge2.
\]
The same count holds with $b,c$ interchanged.

If $C_S(z,x)=\{a\}$, both $b,c$ occur at both $L,C$, contrary to Lemma~\ref{lem:adj}. If $C_S(z,x)$ has size two, say $C_S(z,x)=\{a,b\}$, the count for the missing colour $c$ gives $zL,zC\in E(G_c)$. Lemma~\ref{lem:adj} forces $C_S(z,L)=C_S(z,C)=\{c\}$. The count for colour $b$ therefore yields a contradiction, since $N_b(z)\cap\{x,L,C\}=\{x\}$. Hence $C_S(z,x)=S$. Now use each $a\in S$ in turn. For every $s\in S$ the count gives $|N_s(z)\cap\{x,L,C\}|\ge2$, so $C_S(z,L)\cup C_S(z,C)=S$. By Lemma~\ref{lem:adj}, these sets cannot both be nonempty. The assertion follows.
\end{proof}
Reversing $P$ gives the same statement with $\{L,C\}$ replaced by $\{C,R\}$ and $x_m$ by $x_0$.

\begin{lemma}\label{lem:endpointfree}
If $S$ is endpoint-free, there are $z\notin V(P)$ and $A\subseteq V(P)$, $|A|\ge2$, such that $N_s(z)\cap V(P)=A$ for every $s\in S$. The set $A$ contains no consecutive path vertices. With $L=x_{r-1}$, $C=x_r$ and $R=x_{r+1}$, either
\[
\text{(i)}\quad C\in A,\ L,R\notin A,\qquad\text{or}\qquad
\text{(ii)}\quad L,R\in A,\ C\notin A.
\]
\end{lemma}
\begin{proof}
Choose $z$ by Lemma~\ref{lem:two}, and set $A=A_S(z)$. The endpoint-free condition is preserved under reversal. Every member of $A\setminus\{C\}$ has a safe incident edge. Orienting that edge forwards and applying Lemma~\ref{lem:saturation} shows that this member is joined to $z$ in all three colours. Since at least one member of any consecutive pair in $A$ belongs to $A\setminus\{C\}$ and is therefore joined to $z$ in all three colours, Lemma~\ref{lem:adj} excludes such a pair. If $C\in A$, then $L,R\notin A$; applying Lemma~\ref{lem:saturation} at another member of $A$ also gives $C_S(z,C)=S$. If $C\notin A$, the same lemma forces at least one of $L,R$ to lie in $A$. If just one did, a second member of $A$ would lie outside $\{L,C,R\}$. By the endpoint-free condition, this member is internal and both its incident path edges are safe; applying the lemma in the appropriate orientation forces the other into $A$. Thus both lie in $A$.
\end{proof}

\subsection{Equality in the degree count}
For disjoint sets $U,W$, write $e_c(U,W)$ for the number of $G_c$-edges between them.

\begin{lemma}\label{lem:equality}
Suppose $z\notin V(P)$ and $H\in A\subseteq V(P)$ satisfy:
\begin{enumerate}
\item[(a)] $N_s(z)\cap V(P)=A$ for every $s\in S$;
\item[(b)] $A$ contains no two consecutive vertices of $P$;
\item[(c)] every $q\in Q:=A\setminus\{H\}$ has a safe successor edge $qq^+$.
\end{enumerate}
Then, for every $c\in S$ and $q\in Q$,
\begin{equation}\label{eq:Hq}
Hq^+\in E(G_c).
\end{equation}
For distinct colours $b,c\in S$, let $a$ be the remaining colour and put $R_q=N_c(q)\setminus(N_b(z)\cup N_c(q^+))$. We also have
\begin{align}
R_q&=\{z\}\dcup\{g^+:g\in Q,\ qg^+\in E(G_c)\},\label{eq:Rq}\\
V&=N_b(z)\cup N_c(q^+)\cup R_q.\label{eq:Vunion}
\end{align}
The conclusions hold in either orientation when the hypotheses hold.
\end{lemma}
\begin{proof}
If distinct $w,g\in A$ have safe successor edges, then $w^+g^+\notin E(G_c)$ for every $c\in S$: otherwise the switch with joining edges $wz,zg,w^+g^+$, in the three colours of $S$, gives the excluded interior-certified extension by Lemma~\ref{lem:switch}. Fix distinct $b,c\in S$ and $q\in Q$ as in the statement and put $I_q=N_b(z)\cap N_c(q^+)$. As $q\in A$ and $A$ contains no consecutive path vertices, $q^+\notin A$; thus $zq^+\notin E(G_s)$ for any $s\in S$. Since $zqq^+$ is a rainbow two-edge path and $zq^+\notin\Ecap$, Lemma~\ref{lem:cross} gives $|I_q|\ge|R_q|$. No vertex $p$ outside $P$ lies in $I_q$, since otherwise the safe edge $qq^+$ could be replaced by $qzpq^+$ in colours $a,b,c$. Hence $I_q=A\cap N_c(q^+)$. Also $z\in R_q$, and every $g^+$ with $g\in Q$ and $qg^+\in E(G_c)$ belongs to $R_q$: it is outside $A$ and is nonadjacent to $q^+$ in $G_c$ by the preceding switch exclusion (or by simplicity when $g=q$). Thus
\begin{equation}\label{eq:ineq}
|A\cap N_c(q^+)|\ge |R_q|\ge 1+d_c(q,Q^+).
\end{equation}
Summing \eqref{eq:ineq}, and using $A=Q\dcup\{H\}$ and $A\cap Q^+=\varnothing$, gives
\[
|Q|\le e_c(A,Q^+)-e_c(Q,Q^+)=e_c(\{H\},Q^+)\le |Q|.
\]
This proves \eqref{eq:Hq}. More explicitly,
\[
\sum_{q\in Q}\bigl(|A\cap N_c(q^+)|-1-d_c(q,Q^+)\bigr)
=e_c(\{H\},Q^+)-|Q|\le0.
\]
Each summand is nonnegative by \eqref{eq:ineq}, so both inequalities there are equalities for every $q$. This proves \eqref{eq:Rq}. Finally, the proof of Lemma~\ref{lem:cross} gives
\[
|I_q|\ge n-|N_b(z)\cup N_c(q^+)|\ge |R_q|.
\]
Equality of its ends implies \eqref{eq:Vunion}.
\end{proof}

\subsection{Endpoint cases}
\begin{proof}[Proof of Theorem~\ref{thm:extension}]
Suppose first that $S$ is endpoint-free. Take $z,A$ from Lemma~\ref{lem:endpointfree}. We first show that $x_1,x_{m-1}\in A$. Suppose $x_{m-1}\notin A$. In case (i) take $H=C$; in case (ii) take $H=L$. Then $Q=A\setminus\{H\}$ is nonempty. As $Q\cap\{x_m,L,C\}=\varnothing$, every $q\in Q$ has a safe successor edge and Lemma~\ref{lem:equality} applies. For any $q\in Q$, neither endpoint lies in $N_b(z)$ or $R_q$: neither is an $S$-neighbour of $z$, $x_0$ has no predecessor, and $x_{m-1}\notin Q$. Equation \eqref{eq:Vunion} therefore puts both endpoints in $N_c(q^+)$ for every $c\in S$, yielding a rainbow two-edge path. This proves $x_{m-1}\in A$. The reverse argument, with $H=R$ in case (ii) in the original notation, gives $x_1\in A$.

In case (i), use \eqref{eq:Hq} with $H=C$, $q=x_{m-1}$ forwards and $q=x_1$ backwards. This gives $Cx_m,Cx_0\in E(G_c)$ for all $c\in S$, again a rainbow two-edge path. In case (ii), take $H=L$ and $q=x_{m-1}$; note that $x_{m-1}\ne L$ because the certificate is interior. The vertex $x_0$ lies in neither $N_b(z)$ nor $R_q$, so \eqref{eq:Vunion} gives $x_0x_m\in E(G_c)$, a contradiction.

Now suppose that $S$ is not endpoint-free. Reverse and reindex $P$ if necessary (swapping $L,R$), and choose $zx_0\in E(G_a)$, $a\in S$. The edge $x_0x_1$ is safe, so Lemma~\ref{lem:saturation} gives $C_S(z,x_0)=S$. Lemma~\ref{lem:endpoint} then excludes $zx_m$ from every layer. Put $A=A_S(z)$. The first application of Lemma~\ref{lem:saturation} shows that exactly one of $C_S(z,L)$ and $C_S(z,C)$ equals $S$, and the other is empty. Let $H=C$ if $C\in A$, and $H=L$ otherwise. Every member $w$ of $A\setminus\{H\}$ has a safe successor edge and satisfies $C_S(z,w)=S$ by Lemma~\ref{lem:saturation}, since $C_S(z,x_m)=\varnothing$. Thus $A$ contains no two consecutive vertices of $P$ by Lemma~\ref{lem:adj}. Then $x_0\in Q=A\setminus\{H\}$ and Lemma~\ref{lem:equality} applies. Use it with $q=x_0$. We have $x_m\notin N_b(z)$. If $x_m\in R_{x_0}$, equation \eqref{eq:Rq} forces $x_{m-1}\in Q$ and $x_0x_m\in E(G_c)$, impossible. Hence \eqref{eq:Vunion} gives $x_1x_m\in E(G_c)$. Together with the original colour of $x_0x_1$, this yields a rainbow $u$--$v$ path of length two.
\end{proof}

\section{Terminal extensions}
The extension theorem leaves two cases, with respectively two vertices and one vertex outside the path.

\begin{theorem}[Two-vertex terminal step]\label{thm:terminaltwo}
Suppose that $\dG(u,v)\ge3$. If there is a rainbow $u$--$v$ path of length $n-3$, then there is one of length $n-2$.
\end{theorem}
\begin{proof}
Let $P=x_0\cdots x_m$, where $m=n-3$, $x_0=u$ and $x_m=v$, and suppose that no rainbow $u$--$v$ path has length $m+1$. Write $O=V\setminus V(P)=\{z,q\}$, $F(P)=\{a,b,c\}$.
\emph{Claim.} For every $f\in F(P)$, we have $N_f(x_1,O)=N_f(x_{m-1},O)=\varnothing$.

Suppose, after relabelling the outside vertices and unused colours if necessary, that $zx_1\in E(G_a)$. Since an insertion into $x_0x_1$ is impossible, $zx_0\notin E(G_b)\cup E(G_c)$. The rainbow two-edge path $zx_1x_0$ and (LO) give $d_b(z)+d_c(x_0)\ge n$. Define
\[
I_b=\{j\in\{0,\ldots,m-1\}:zx_{j+1}\in E(G_b)\},\qquad
I_c=\{j\in\{0,\ldots,m-1\}:x_0x_j\in E(G_c)\}.
\]
Because $zx_0\notin E(G_b)$ and $x_0x_m\notin E(G_c)$, we have $|I_b|=d_b(z,V(P))$ and $|I_c|=d_c(x_0,V(P))$. If $j\in I_b\cap I_c$, then $j\ge1$ by simplicity. For $j=1$, insert $z$ into $x_1x_2$ using colours $a,b$. For $j>1$, the path
\[
x_0-x_j\overleftarrow P x_1-z-x_{j+1}Px_m
\]
uses colours $c,a,b$ on its three joining edges and retains the colours of all other edges. In either case we obtain a rainbow $u$--$v$ path of length $m+1$. Hence $I_b\cap I_c=\varnothing$ and
\[
d_b(z,V(P))+d_c(x_0,V(P))\le m.
\]
Also, $d_b(z,O)+d_c(x_0,O)\le2$, since $zx_0\notin E(G_c)$ and there are only two outside vertices. Thus $n\le d_b(z)+d_c(x_0)\le m+2=n-1$, a contradiction. Reversing $P$ proves the claim for $x_{m-1}$.

Connectedness guarantees an $F(P)$-incidence. Choose one minimizing $\min\{i,m-i\}$, and relabel the outside vertices and unused colours so that it is $(zx_i,a)$, orienting $P$ so that $i\le m-i$. If $i>0$, minimality gives $zx_0,zx_m\notin E(G_f)$ for every $f\in F(P)$. Reading $P$ in reverse and applying the observation following Lemma~\ref{lem:ear} with $S=F(P)$, we obtain $zq\in E(G_b)$ and $qx_{i-1}\in E(G_c)$ in the original indexing, since $q$ is the only outside vertex other than $z$. This contradicts the minimality of $i$. Thus $i=0$. Applying Lemma~\ref{lem:ear} with $S=F(P)$ gives $qx_1\in E(G_c)$, contrary to the claim.
\end{proof}

\begin{lemma}[One-vertex terminal step]\label{lem:terminalone}
Suppose that $\dG(u,v)\ge3$. If there is a rainbow $u$--$v$ path of length $n-2$, then there is a rainbow Hamilton $u$--$v$ path.
\end{lemma}
\begin{proof}
Suppose otherwise. Let $P=x_0\cdots x_m$, where $m=n-2$, $x_0=u$ and $x_m=v$, let $z$ be the omitted vertex, and let $F(P)=\{a,b\}$. By Lemma~\ref{lem:endpoint}, after reversing $P$ and interchanging $a,b$ if necessary, we may assume $zx_m\notin E(G_b)$: if $zx_m$ has both colours, $zx_0$ has neither.

Since each layer is $2$-connected, $d_a(z)\ge2$. Choose $x_i\in N_a(z)\setminus\{x_m\}$, put $x=x_i$, $y=x_{i+1}$, and let $\gamma$ be the assigned colour of $xy$. Insertion is impossible, so $zy\notin E(G_b)$. Also $zy\notin E(G_\gamma)$, since otherwise deleting $xy$ leaves $\gamma$ unused and replacing $xy$ by $xzy$ in colours $a,\gamma$ gives a rainbow Hamilton path. The rainbow two-edge path $zxy$ and (LO) give $d_b(z)+d_\gamma(y)\ge n$.
Define
\[
I_b=\{j\in\{0,\ldots,m-1\}:zx_j\in E(G_b)\},\qquad
I_\gamma=\{j\in\{0,\ldots,m-1\}:yx_{j+1}\in E(G_\gamma)\}.
\]
If $j\in I_b\cap I_\gamma$, then $j=i$ is impossible by simplicity, and $j=i+1$ is excluded by $zy\notin E(G_b)$. For $j=i-1$, insert $z$ into $x_{i-1}x_i$ using colours $b,a$. For $j<i-1$ or $j>i+1$, use the corresponding path-switch construction \eqref{eq:earswitch} in colours $b,a,\gamma$ or $a,b,\gamma$, respectively, on its three joining edges. The original edge $xy$ is deleted, so its colour $\gamma$ becomes unused and may be assigned to the joining edge $yx_{j+1}$. All retained edges keep their colours. Each construction gives a rainbow Hamilton $u$--$v$ path, a contradiction. Thus $I_b\cap I_\gamma=\varnothing$.

Since $zx_m\notin E(G_b)$ and $z$ is the only outside vertex, $d_b(z)=|I_b|$. Moreover, $zy\notin E(G_\gamma)$ gives $d_\gamma(y)\le |I_\gamma|+1$. Consequently
\[
n\le d_b(z)+d_\gamma(y)\le |I_b|+|I_\gamma|+1\le m+1=n-1,
\]
a contradiction.
\end{proof}

\section{Completing the path-length spectrum}
The only special initial constructions occur when the prescribed vertices have rainbow distance three or four.

\begin{lemma}\label{lem:initial}
Put $d=\dG(u,v)\in\{3,4\}$. If $n\le8$, every length from $d$ to $n-1$ is realized by a rainbow $u$--$v$ path. If $n\ge9$, there is an interior-certified rainbow $u$--$v$ path of length $m\le7$, and every length from $d$ to $m$ is realized.
\end{lemma}
\begin{proof}
Let $P=x_0\cdots x_d$ be a shortest rainbow $u$--$v$ path. Relabel the colours so that its edges receive $1,\ldots,d$ in order.

\emph{Case 1: $d=4$.} The case $n=5$ is immediate. For $n\ge6$, Lemmas~\ref{lem:four} and \ref{lem:insertion} give length five. For $n=6$ this completes the spectrum; for $n=7$ use Lemma~\ref{lem:terminalone}; for $n=8$ use Theorem~\ref{thm:terminaltwo} followed by Lemma~\ref{lem:terminalone}.

Assume $n\ge9$. An insertion into $x_1x_2$ or $x_2x_3$ gives the required interior-certified path of length five.

Suppose neither internal edge admits an insertion. Choose distinct $a,b,c,e\in F(P)$. Apply Lemma~\ref{lem:four} at indices $0$ and $1$, with colour pairs $(a,b)$ and $(e,c)$, respectively. Since the internal insertions are excluded, there are $z,q\notin V(P)$ with
\[
x_0z\in E(G_a),\quad zx_1\in E(G_b),\quad x_3q\in E(G_c),\quad qx_4\in E(G_e).
\]
These vertices are distinct, since otherwise $x_0zx_3x_4$ would be a rainbow path of length three. Hence
\[
Q=x_0zx_1x_2x_3qx_4
\]
has length six and edge colours $a,b,2,3,c,e$. In particular, $1,4\in F(Q)$. If $Q$ is interior-certified, we are done. Otherwise, $zx_2,\ x_1x_3,\ x_2q\notin E(G_1)\cup E(G_4)$.
By the minimality of the length of $P$, we also have
\[
zx_3,\ zx_4,\ x_0x_3\notin E(G_1),\qquad
x_2x_4,\ x_1q,\ x_1x_4\notin E(G_4).
\]
For example, $zx_3\in E(G_1)$ gives the shorter path $x_0zx_3x_4$ in colours $a,1,4$, and $x_1q\in E(G_4)$ gives $x_0x_1qx_4$ in colours $1,4,e$. Likewise, the remaining four possible edges $zx_4,x_0x_3,x_2x_4,x_1x_4$ would give the respective shorter paths $x_0zx_4$, $x_0x_3x_4$, $x_0x_1x_2x_4$, $x_0x_1x_4$, in colours $(a,1)$, $(1,4)$, $(1,2,4)$ and $(1,4)$. Thus each of
\[
d_1(z,V(Q)),\quad d_4(x_2,V(Q)),\quad d_4(x_1,V(Q)),\quad d_1(x_3,V(Q))
\]
is at most three. Applying (LO) to $zx_1x_2$ and $x_1x_2x_3$ yields $\dg(z)+\dg(x_2)\ge n$ and $\dg(x_1)+\dg(x_3)\ge n$. For $R=V\setminus V(Q)$, therefore,
\[
d_1(z,R)+d_4(x_2,R)+d_4(x_1,R)+d_1(x_3,R)\ge2n-12.
\]
If both $N_1(z,R)\cap N_4(x_1,R)$ and $N_4(x_2,R)\cap N_1(x_3,R)$ were empty, this sum would be at most $2|R|=2n-14$. A vertex in either intersection can consequently be inserted into $zx_1$ or $x_2x_3$, using colours $1,4$. Lemma~\ref{lem:insertion} gives an interior-certified path of length seven.

\emph{Case 2: $d=3$.} The case $n=4$ is immediate. For $n\ge5$, Lemmas~\ref{lem:four} and \ref{lem:insertion} give length four, completing $n=5$; Lemma~\ref{lem:terminalone} completes $n=6$.

For $n\ge7$, choose distinct $a,b,c,e\in F(P)$ and put $O=V\setminus V(P)$. Lemma~\ref{lem:chords} and (LO) give $d_a(x_0,O)+d_b(x_2,O)\ge n-3=|O|+1$.
Hence $N_a(x_0,O)\cap N_b(x_2,O)$ contains a vertex $w$; similarly, $N_c(x_1,O)\cap N_e(x_3,O)$ contains a vertex $q$. Since $w=q$ would give the rainbow two-edge path $x_0wx_3$, these vertices are distinct. Thus
\[
Q=x_0wx_2x_1qx_3
\]
is rainbow of length five, with edge colours $a,b,2,c,e$. For $n=7$ apply Lemma~\ref{lem:terminalone}; for $n=8$ apply Theorem~\ref{thm:terminaltwo} followed by Lemma~\ref{lem:terminalone}.

For $n\ge9$, we are done if $Q$ is interior-certified. Otherwise, for distinct colours $s,t$, the sets $N_s(u)$ and $N_t(v)$ are disjoint subsets of $V\setminus\{u,v\}$. Consequently $\dg(u)+\dg(v)\le n-2$.
Neither $ux_2$ nor $x_1v$ belongs to $\Ecap$: either common edge would give a rainbow $u$--$v$ two-edge path. Applying (LO) twice and adding gives
\begin{equation}\label{eq:initdegree}
\dg(x_1)+\dg(x_2)\ge n+2.
\end{equation}
Since $n\ge9$, there are at least two colours in $[n]\setminus\{1,2,3,a,b,c,e\}$. Choose distinct $h,k$ from this set. Both colours are unused on $P$ and $Q$, and the minimality of the length of $P$ gives
\[
ux_2\notin E(G_k),\qquad x_1v\notin E(G_h).
\]
By \eqref{eq:initdegree}, $|N_h(x_1)\cap N_k(x_2)|\ge2$.
This intersection avoids $V(Q)$. The preceding nonedges exclude $u,v$, and simplicity excludes $x_1,x_2$. An edge $wx_1\in E(G_h)$ or $qx_2\in E(G_k)$ would give an interior certificate for $Q$, so $w,q$ are excluded as well. We may therefore insert a vertex of the intersection into $x_2x_1$ using colours $k,h$. The now unused colour $2$ certifies the resulting path of length six. The inserted vertex has internal neighbours $x_2,x_1$, so the certificate is interior.
\end{proof}

\begin{proof}[Proof of Theorem~\ref{thm:main}]
Put $d=\dG(u,v)$. Once an interior-certified path of length $m$ is available and all lengths from $d$ to $m$ are realized, repeatedly apply Theorem~\ref{thm:extension} while at least four colours are unused. An extension by two also gives the intermediate length by deleting the vertex specified by its deletion certificate. Continue with the longer interior-certified path. As a length-$m$ rainbow path has $n-m$ unused colours, each extension starts at length at most $n-4$ and ends at most at $n-2$. Thus a non-Hamilton initial path reaches length $n-3$ or $n-2$, and Theorem~\ref{thm:terminaltwo} and Lemma~\ref{lem:terminalone} complete the path-length spectrum. A Hamilton initial path needs no extension.

For $d\ge5$ and $d\le n-3$, apply Lemma~\ref{lem:four} at index $1$ of a shortest path. Both candidate insertion edges are internal, so Lemma~\ref{lem:insertion} gives an interior-certified path of length $d+1$. The preceding argument completes the spectrum. If $d=n-2$, Lemma~\ref{lem:four} gives a Hamilton path directly; the case $d=n-1$ is immediate. For $d=3,4$, Lemma~\ref{lem:initial} supplies either the full spectrum or the required initial interior-certified path.
\end{proof}

\section*{Data availability}
No empirical datasets were generated or analysed.

\section*{Declaration of generative AI use}
OpenAI ChatGPT assisted with literature checks, mathematical suggestions, language editing and auxiliary code. The authors are responsible for the proofs, references and final text.

\section*{Acknowledgements}
The research is supported by the National Natural Science Foundation of China (No.\ 12171088).

\end{document}